\documentclass[10pt,letterpaper]{article}
\usepackage{amsmath,amsfonts,amssymb,amsthm,booktabs}
\usepackage{microtype}
\usepackage{xurl}
\usepackage{hyperref}

\DeclareMathOperator{\Mult}{Mult}

\providecommand{\Syl}{{\mathrm{Syl}}}

\providecommand{\Alt}{{\mathrm{Alt}}}

\providecommand{\N}{{\mathrm{N}}} 
\providecommand{\C}{{\mathrm{C}}}
\providecommand{\Z}{{\mathrm{Z}}}

\providecommand{\rmO}{{\mathrm{O}}}
\providecommand{\F}{{\mathrm{F}}} 
\providecommand{\R}{{\mathrm{R}}} 
\providecommand{\M}{{\mathrm{M}}} 

\providecommand{\teq}{{\ \trianglelefteq \ }}

\providecommand{\gen}[1]{\langle #1 \rangle}

\providecommand{\gen}[1]{\langle #1 \rangle}
\providecommand{\gen}[1]{\langle #1 \rangle}

\providecommand{\olx}{{\overline{x}}}

\providecommand{\olG}{{\overline{G}}}

\providecommand{\olX}{{\overline{X}}}

\providecommand{\Ind}{{\operatorname{Ind}}}

\providecommand{\xa}{\alpha}

\providecommand{\xg}{\gamma}

\providecommand{\xm}{\mu}

\newtheorem{lemma}{Lemma}

\newtheorem*{maintheorem}{Main Theorem}
\newtheorem*{question}{Question}
\newtheorem*{conjecture}{Conjecture}
\theoremstyle{remark}

\makeatletter
\let\authorfootnotemark\@makefnmark
\AddToHook{cmd/@maketitle/before}{\let\@makefnmark\authorfootnotemark}
\makeatother

\title{On finite groups whose noncentral conjugacy class sizes are divisible by the smallest one}
\author{
    Wei Zhou\thanks{The first author was supported by the China Scholarship Council (Project No.~202510100044).
        Email: zhouwyx@outlook.com.}%
    \footnotemark[3]\footnotemark[4],
    Ilya Gorshkov\thanks{The study was carried out within the framework of the state contract of the Sobolev Institute of Mathematics (project FWNF-2026-0017).
        Email: ilygor8@gmail.com.}%
    \footnotemark[3]
}
\date{}

\begin{document}
    \maketitle
    \footnotetext[3]{Sobolev Institute of Mathematics, Novosibirsk 630090, Russia.}
    \footnotetext[4]{This work was supported by the Mathematical Center in Akademgorodok
        under agreement No.~075-15-2025-348 with the Ministry of Science and Higher Education of the Russian Federation.}

    \noindent\textbf{Abstract.}
    Let $G$ be a finite nonabelian group,
    and let $a>1$ be the smallest size of a conjugacy class of a noncentral element.
    Write $\M(G)$ for the subgroup generated by the center of $G$
    and by all elements of class size $a$.
    If $a$ divides every noncentral conjugacy class size,
    then $\M(G)$ is contained in the Fitting subgroup of $G$
    and has nilpotency class at most three.
    This bound is sharp.



    \begin{flushright}
        \emph{Dedicated to L.~S.~Kazarin on the occasion of his 80th birthday}
    \end{flushright}

    \section*{Introduction}
    All groups considered in this paper are finite.
    For an element $x$ of a group $G$, the \emph{index} of $x$ in $G$,
    denoted by $\Ind(G,x)$, is defined as $|G:\C_G(x)|$,
    which equals the size of the conjugacy class of $x$ in $G$.
    Let $\N(G)$ denote the set of indices of all elements in $G$,
    and set $\N^*(G)=\N(G)\setminus \{1\}$.
    If $G$ is abelian, let $\M(G)=G$.
    Otherwise, put $m(G)=\min \N^*(G)$ and define
    $$
        \M(G)=\gen{x\in G \mid \Ind(G,x)=m(G) \text{ or } \Ind(G,x)=1}.
    $$

    The set of indices provides fairly good control over the structure of a finite group.
    For instance, it was proved in \cite{Gor19} that, among groups with a trivial center,
    finite simple groups are uniquely determined by their set of indices.
    A survey by A. Camina and R. Camina \cite{Camina2011} contains a wealth of information
    regarding groups with restrictions on the set of indices.
    The survey also poses several questions.
    One of these is formulated as follows:

    \begin{question}[{\cite[Question~9]{Camina2011}}]
        If the indices of $G$ are linearly ordered by divisibility, what can be said about $G$?
    \end{question}

    We formulate the following conjecture.
    \begin{conjecture}
        If $\N(G)$ is linearly ordered by divisibility, then $G$ is solvable.
    \end{conjecture}
    We tested this conjecture using the libraries of small groups and perfect groups in \cite{GAP};
    no counterexamples were found.
    We remark that N. Yang and I. Gorshkov \cite{YangGorshkov2025} asked more generally whether
    a finite group $G$ must be solvable if every element of $\N(G)$ divides a single element of $\N(G)$
    (equivalently, $\max\N(G)$).
    However, this stronger question has a negative answer: for example, the nonsolvable group
    $G=\mathrm{PerfectGroup}(37500,1)$ in \cite{GAP} has
    $\N(G)=\{1,20,30,60,375,500,750,1500\}$, where every index divides $1500$.

    Note that if the indices of a nonabelian group $G$ are linearly ordered by divisibility,
    then $m(G)$ divides every element of $\N^*(G)$.
    In the present work, we investigate this more general condition and prove the following result.

    \begin{maintheorem}\phantomsection\label{main}
        Let $G$ be a finite nonabelian group and let $a=m(G)$.
        If $a$ divides every element of $\N^*(G)$,
        then $\M(G)\leq\F(G)$ and $\M(G)$ has nilpotency class at most three.
        This bound is sharp.
    \end{maintheorem}

    In the special case where $\N(G)=\{1,a\}$ with $a>1$, we have $\M(G)=G$.
    N. It\^o \cite[p.~17, (I)]{Ito1953} proved that $G$ is nilpotent,
    and K. Ishikawa \cite[Main Theorem]{Ishikawa2002} showed that $G$ has nilpotency class at most three.
    Thus our \hyperref[main]{Main Theorem} generalizes their results.

    Structural conditions on $G$ can also imply that $\M(G)$ is nilpotent.
    For example, A. Mann \cite{Mann2006} showed that if $G$ is a finite $p$-group,
    then $\M(G)$ has nilpotency class at most three.
    I. M. Isaacs \cite[Theorem~A]{Isaacs2008} obtained the same bound
    whenever $G$ has an abelian normal subgroup $A$ such that $\C_G(A)=A$.
    For a generalization of Isaacs' theorem, see M. K. Yadav \cite{Yadav2013}.
    A. Moret\'o \cite{Moreto2023} showed that for a solvable group $G$ with $\Z(G)=1$,
    one has $\M(G)\leq\Z(\F(G))$
    if the smallest noncentral class size is prime
    or if every chief factor of $G$ has rank at most two.
    Our \hyperref[main]{Main Theorem} gives a sufficient condition for $\M(G)$ to be nilpotent
    that can be read directly from the set of conjugacy class sizes of $G$.

    \section{Preliminaries}\label{preliminaries-section}

    \begin{lemma}[{\cite[Proposition 2.12]{DJ}}]\label{dolfi-jabara}
        Let $G$ be a $p$-solvable group, where $p$ is a prime,
        and let $u\in G\setminus\Z(G)$ be a $p'$-element.
        If $|\C_G(v)|_p\leq|\C_G(u)|_p$ for every noncentral $v\in G$, then $u\in\rmO_{p'}(G)$.
    \end{lemma}

    We write $\R(G)$ for the solvable radical of $G$,
    that is, the largest solvable normal subgroup of $G$.

    \begin{lemma}\label{radical}
        Let $x$ be a noncentral $p$-element of $G$,
        and suppose that $\Ind(G,x)_{p'}$ divides every element of $\N^*(G)$.
        Put $X=\gen{x^G}$ and $P=\rmO_p(X)$.
        Then $[\R(G),x]\leq\rmO_p(G)$ and $\R(X/P)=\Z(X/P)$ is a $p'$-group.
        Moreover, if $x\in\R(G)$, then $x\in\rmO_p(G)$.
        In particular, if $X$ is solvable, it is a $p$-group.
    \end{lemma}

    \begin{proof}
        If $\pi(G)=\{p\}$, then the statement clearly holds.
        Assume now that $|\pi(G)|>1$.
        Let $R=\R(G)$ and $q\in \pi(G)\setminus \{p\}$.
        Choose $Q\in\Syl_q(\C_G(x))$ and let $H=RQ\gen{x}$.
        It is clear that $H$ is solvable.
        For $v\in H\setminus\Z(H)$, we have
        $$
            |\C_H(v)|_q\leq|\C_G(v)|_q\leq|\C_G(x)|_q
            =|Q|=|\C_H(x)|_q.
        $$
        If $x\notin \Z(H)$, then $x\in\rmO_{q'}(H)$ by Lemma~\ref{dolfi-jabara}.
        This also holds when $x\in\Z(H)$.
        Hence $[R,x]\leq R\cap \rmO_{q'}(H)=\rmO_{q'}(R)$,
        and if $x\in R$ then $x\in\rmO_{q'}(R)$.
        Thus $[R,x]\leq\bigcap_{q\in\pi(G)\setminus\{p\}}\rmO_{q'}(R)
            = \rmO_p(R)=\rmO_p(G)$
        and $x\in R$ implies $x\in\rmO_p(G)$.

        Let $T=\R(X)$.
        Since $T\teq G$, we have $T\leq R$, and hence $[T, X]\leq [R, X]\leq \rmO_p(G)$.
        It follows that $[T,X]\leq T\cap\rmO_p(G)=\rmO_p(T)=P$.
        Thus $T/P$ is central in $X/P$ and is clearly a $p'$-group.
        Since $P$ is solvable, $\R(X/P)=T/P=\Z(X/P)$.
        Finally, if $X$ is solvable, then $x\in R$, and hence $x\in \rmO_p(G)$,
        which implies that $X\leq \rmO_p(G)$ is a $p$-group.
    \end{proof}

    \begin{lemma}\label{quotient}
        Let $P$ be a normal $p$-subgroup of $G$ and $a$ be a positive integer.
        If $a$ divides every element of $\N^*(G)$,
        then $a_{p'}$ divides every element of $\N^*(G/P)$.
        Moreover, if $\Ind(G,x)=a$ and $xP\notin\Z(G/P)$,
        then $\Ind(G/P,xP)_{p'}=a_{p'}$.
    \end{lemma}

    \begin{proof}
        Let $y\in G$ be such that $yP\notin \Z(G/P)$.
        Set $b=\Ind(G/P,yP)$,
        and let $H$ be the inverse image of $\C_{G/P}(yP)$.
        For $t\in yP$, we have $\C_G(t)\leq H$ and $\Ind(G,t)=b\,\Ind(H,t)$.
        It is clear that $t\notin \Z(G)$.
        Since $a$ divides $\Ind(G,t)$, $a/\gcd(a,b)$ divides $\Ind(H,t)$.
        Hence every $H$-orbit on $yP$ has size divisible by $a/\gcd(a,b)$.
        By summing these sizes, we have $a/\gcd(a,b)\mid|P|$, which implies that $a_{p'}\mid b$.
        Finally, if $\Ind(G,x)=a$, then $\Ind(G/P,xP)$ divides $a$.
        Since $a_{p'}$ also divides $\Ind(G/P, xP)$, we have $\Ind(G/P,xP)_{p'}=a_{p'}$.
    \end{proof}

    \begin{lemma}\label{centralshift}
        Let $x$ be a noncentral $p$-element of $G$,
        and suppose that $a=\Ind(G,x)$ divides every element of $\N^*(G)$.
        Put $X=\gen{x^G}$.
        If some prime $q\ne p$ divides $a$,
        then $x=zd$ for a central $p$-element $z$ and a $p$-element $d\in[X,G]$.
    \end{lemma}

    \begin{proof}
        Let $C=\C_G(x)$.
        Choose $Q\in\Syl_q(C)$, and $S\in \Syl_q(G)$ such that $Q\leq S$.
        Since $q\mid a$, we have $Q<S$.
        Thus we may choose $u\in\N_S(Q)\setminus Q$, so that $\gen{Q,u}$ is a $q$-subgroup strictly larger than $Q$.
        If $y\in\C_G(\gen{Q,u})\setminus\Z(G)$, then $|\C_G(y)|_q\ge|\gen{Q,u}| >|Q|=|C|_q$, contradicting $a\mid\Ind(G,y)$.
        Hence $\C_G(\gen{Q,u})=\Z(G)$.

        Let $L=\C_G(Q)$.
        We show that every $q$-element of $L$ lies in $Q$.
        Suppose that $y$ is a $q$-element of $L\setminus Q$.
        Since $y$ centralizes $Q$, $\gen{Q,y}$ is a $q$-group strictly larger than $Q$.
        If $y\in \Z(G)$, then $\gen{Q,y}\leq C$, contradicting $Q\in\Syl_q(C)$.
        Thus $y\notin\Z(G)$.
        However, since $\gen{Q,y}\leq\C_G(y)$, we have
        $$
            |Q| < |\gen{Q,y}| \leq |\C_G(y)|_q \leq |C|_q = |Q|,
        $$
        which is a contradiction.
        Hence every $q$-element of $L$ lies in $Q\cap L=\Z(Q)$.
        It follows that $\Z(Q)$ is a Sylow $q$-subgroup of $L$, which is central in $L$ by definition.
        By the Schur--Zassenhaus theorem, $\Z(Q)$ has a complement $K$ in $L$, and hence
        $ L=\Z(Q)\times K $.
        Since $K$ is characteristic in $L=\C_G(Q)$ and $u\in \N_S(Q)$ normalizes $L$, it follows that $u\in \N_G(K)$.
        Moreover, $x\in K$ since $x$ is a $p$-element in $L$, and hence $[x,u]\in K$.

        Let $H=K\cap[X,G]$.
        Since $u$ normalizes both $K$ and $[X,G]\teq G$, it normalizes $H$.
        Moreover, $[x,u]\in K\cap[X,G]=H$, so $(xh)^u=x[x,u]h^u\in xH$ for every $h\in H$.
        Thus the $q$-group $\gen{u}$ acts by conjugation on the coset $xH$ of $q'$-size,
        and hence fixes some $z_0\in xH$.
        Then $z_0\in K\leq\C_G(Q)$ and $z_0\in\C_G(u)$, so $z_0\in\C_G(\gen{Q,u})=\Z(G)$.
        Since $z_0\in xH\subseteq x[X,G]$ and $x$ is a $p$-element,
        the image $z_0[X,G]=x[X,G]$ in $G/[X,G]$ is a $p$-element.
        Hence the $p$-part $z$ of $z_0$ also satisfies $z[X,G]=x[X,G]$.
        Let $d=z^{-1}x\in[X,G]$.
        Since $z\in\Z(G)$ and $x$ are commuting $p$-elements, $d$ is a $p$-element.
        Hence $x=zd$, as required.
    \end{proof}

    We now collect two results on finite nonabelian simple groups that will be used in Lemma~\ref{simpleinput}.
    Recall that the \emph{prime graph} (or \emph{Gruenberg--Kegel graph}) $\mathrm{GK}(G)$ of a group $G$
    is the graph whose vertex set is $\pi(G)$,
    with two distinct vertices $p$ and $q$ adjacent if and only if $G$ contains an element of order $pq$.

    \begin{lemma}[{\cite[Proposition~3.8]{AkbariMoghaddamfar2015}}]\label{Gr}
        Let $S$ be a finite nonabelian simple group.
        If some vertex $p\in\pi(S)$ is adjacent to every other vertex of $\mathrm{GK}(S)$,
        then $S\cong\Alt_n$ with $n-\ell_n\ge 3$, where $\ell_n$ is the largest prime at most $n$.
    \end{lemma}

    We denote the Schur multiplier of a group $S$ by $\Mult(S)$.

    \begin{lemma}[{\cite[Corollary~2.5]{BeltranFelipeShao2015}}]\label{Gur}
        Let $S$ be a finite nonabelian simple group and $p\in\pi(S)$.
        Then $|\Mult(S)|_p<|S|_p$.
    \end{lemma}

    \begin{lemma}\label{simpleinput}
        Let $S$ be a finite nonabelian simple group, $p\in\pi(S)$, and let $s\ne1$ be a $p$-element of $S$.
        Then
        $$
            \Ind(S,s)_{p'}\nmid|\Mult(S)|.
        $$
    \end{lemma}

    \begin{proof}
        Let $m=\Ind(S,s)_{p'}$ and $\xm=|\Mult(S)|$.
        Suppose for a contradiction that $m\mid\xm$.

        If there exists $q\in\pi(S)\setminus\{p\}$ such that $q$ is not adjacent to $p$ in $\mathrm{GK}(S)$,
        then $|\C_S(s)|$ is not divisible by $q$, and consequently $|S|_q=\Ind(S,s)_q=m_q$.
        In particular, $|S|_q$ divides $\xm_q$,
        which contradicts Lemma~\ref{Gur}.

        Hence $p$ is adjacent to every other vertex of $\mathrm{GK}(S)$.
        By Lemma~\ref{Gr}, $S\cong\Alt_n$ with $n-\ell_n\ge 3$.
        In particular, $n\ge 10$, and hence $\xm=2$ by \cite[(33.15)(1)]{Aschbacher2000}.
        Choose $P\in\Syl_p(S)$ containing $s$.
        Since $S$ is nonabelian simple and $s\ne 1$, we have $\gen{s^S}=S\not\le P$,
        so there exists $t\in s^S\setminus P$.
        Then $\gen{t}\C_P(t)$ is a $p$-subgroup of $\C_S(t)$ properly containing $\C_P(t)$, so
        $$
            p\,|\C_P(t)|\le|\gen{t}\C_P(t)|\le|\C_S(t)|_p=|\C_S(s)|_p.
        $$
        Since $t^P\subseteq S\setminus P$ and $s\in P$, the orbit $t^P$ is a proper subset of $s^S$.
        Therefore,
        $$
            \Ind(S,s)=|s^S|>|t^P|=\frac{|P|}{|\C_P(t)|}
            \ge p\,\frac{|S|_p}{|\C_S(s)|_p}
            =p\,\Ind(S,s)_p.
        $$
        It follows that $m>p\ge 2=\xm$, contradicting $m\mid\xm$.
    \end{proof}

    \section{Proof of the Main Theorem}\label{proofmain}

    We first show that every $p$-element of class size $a$ is contained in $\rmO_p(G)$.
    Suppose otherwise, and choose a counterexample $G$ with $|G|$ minimal.
    Let $x\in G\setminus\rmO_p(G)$ be a $p$-element of class size $a$.
    Set $C=\C_G(x)$ and $X=\gen{x^G}$.

        \medskip\noindent\emph{Step 1. For any $H$ such that $C < H < G$, it holds that $x \in \rmO_p(H)$.}

        For every $v\in H\setminus\Z(H)$, we have $|\C_H(v)|\mid|\C_G(v)|\mid|C|$,
        so $\Ind(H,x)=|H:C|$ divides every element of $\N^*(H)$.
        Since $|H:C|>1$, it follows that $m(H)=|H:C|$, and the minimality of $|G|$ yields $x\in\rmO_p(H)$.

        Let $\bar{\ }\colon G \to G/\rmO_p(X)$ be the natural homomorphism, and let $m=a_{p'}$.

        \medskip\noindent\emph{Step 2. We have $\olX=[\olX,\olG]$,
        $\R(\olX)=\Z(\olX)$, $\Ind(\olG,\olx)_{p'}=a_{p'}$, and $a_{p'}\mid b$ for all $b\in\N^*(\olG)$.}

        By Lemma~\ref{radical}, $X$ is nonsolvable.
        It follows that $a=\Ind(G,x)$ is not a prime power;
        otherwise, $X=\gen{x^G}$ would be solvable by \cite[Main Theorem]{Kazarin}.
        In particular, some prime $q\ne p$ divides $a$.

        Let $P=\rmO_p(X)\teq G$.
        By Lemma~\ref{centralshift}, $x=zd$ for a central $p$-element $z$ and a $p$-element $d\in[X,G]$.
        Since $z=xd^{-1}\in X$, we have $z\in P$, and thus $\olx\in[\olX,\olG]$.
        As $[\olX,\olG]\teq\olG$ and $\olX=\gen{\olx^{\,\olG}}$, it follows that $\olX=[\olX,\olG]$.
        By Lemma~\ref{radical}, $Z=\R(\olX)=\Z(\olX)$ is a $p'$-group.
        Since $\olX$ is nonsolvable, $\olx\notin\Z(\olG)$.
        By Lemma~\ref{quotient}, $\Ind(\olG,\olx)_{p'}=m$ and $m\mid b$ for all $b\in\N^*(\olG)$.

        \medskip\noindent\emph{Step 3. Let $C_0=\C_{\olG}(\olx)$. We have that
        $\olX=L_1\cdots L_k$ is a product of commuting isomorphic quasisimple groups, $C_0$ acts by conjugation transitively on $\{L_1,\ldots,L_k\}$, and $\olG=\olX C_0$.}

        Choose a minimal normal subgroup $N/Z$ of $\olG/Z$ contained in $\olX/Z$.
        Since $\R(\olX/Z)=1$, we have $N/Z=(A_1/Z)\times\cdots\times(A_k/Z)$,
        where $A_1/Z,\ldots,A_k/Z$ are isomorphic to a nonabelian simple group $S$ and permuted transitively by $\olG$.
        For each $i$, let $L_i=A_i'$.
        Since $A_i/Z\cong S$ is nonabelian simple, $A_i=L_iZ$.
        As $Z=\Z(\olX)$, we obtain $L_i=A_i'=[L_iZ,L_iZ]=L_i'$ and $L_i/(L_i\cap Z)\cong L_iZ/Z=A_i/Z\cong S$.
        In particular, $L_i$ is quasisimple with $\Z(L_i)=L_i\cap Z$.
        For $i\ne j$, we have $[L_i,L_j]\leq[A_i,A_j]\leq Z=\Z(\olX)$, so $[L_i,L_j,L_i]=[L_j,L_i,L_i]=1$.
        By the three subgroups lemma, $[L_i,L_j]=[L_i',L_j]=1$.
        Thus $L_1,\ldots,L_k$ are commuting isomorphic quasisimple groups permuted transitively by $\olG$.

        Let $J=L_1\cdots L_k\teq\olG$.
        We have $JZ=A_1\cdots A_k=N$, so $J/(J\cap Z)\cong JZ/Z=N/Z\cong S^k$.
        Since $J\cap Z\leq\Z(J)$ and $\Z(S^k)=1$, it follows that $\Z(J)=J\cap Z$ and $J/\Z(J)\cong S^k$.
        Moreover, $\rmO_p(J)\leq\rmO_p(\olX)=1$.

        The element $\olx$ does not centralize $J$,
        since otherwise all its $\olG$-conjugates would centralize $J$, forcing $J\leq\Z(\olX)=Z$.
        Hence $C$ is a proper subgroup of the inverse image $H$ of $JC_0$.
        If $H<G$, then $x\in\rmO_p(H)$ by Step~1, so $\olx\in\rmO_p(JC_0)$ and
        $$
            [J,\olx]\leq J\cap\rmO_p(JC_0)\leq\rmO_p(J)=1,
        $$
        a contradiction.
        Therefore $H=G$ and so $\olG=JC_0$.
        It follows that $\olx^{\,\olG}=\olx^{\,J}$, and hence $\olX=\gen{\olx^{\,J}}\leq J\gen{\olx}\leq\olX$,
        which implies that $\olX=J\gen{\olx}$.
        Since both $J$ and $C_0$ act trivially on the cyclic quotient $\olX/J$,
        we have $[\olX,\olG]\leq J$, and thus $\olX=J$ by Step~2.
        Since $J$ normalizes each $L_i$ and $\olG=JC_0$ acts transitively on $\{L_1,\ldots,L_k\}$,
        $C_0$ also acts transitively on $\{L_1,\ldots,L_k\}$.
        \medskip\noindent\emph{Step 4. Every $p$-element of class size $a$ lies in $\rmO_p(G)$, and hence $\M(G)\leq\F(G)$.}

        Since $C_0$ fixes $\olx$ and permutes $L_1,\ldots,L_k$ transitively,
        the components $s_1,\ldots,s_k$ of $\olx$ in $J/\Z(J)\cong S^k$ are $p$-elements
        with a common class size $c=\Ind(S,s_i)$.
        Since $\olx\notin\Z(J)$, at least one $s_i$ is nontrivial.
        As all $s_i$ have the same class size $c$ in $S$, every $s_i$ is nontrivial and $c>1$.
        The image of $\olx$ in $S^k$ has class size $c^k$, which divides $\Ind(J,\olx)=\Ind(\olG,\olx)$.
        Taking $p'$-parts gives $c_{p'}^k\mid m$.

        Moreover, $m\mid\Ind(J,\olx)\mid|J|$, and $J$ is a union of $\olG$-conjugacy classes.
        By Step~2 and the class equation for $J$, we have $m\mid|J\cap\Z(\olG)|$.
        Each $\Z(L_i)$ is a quotient of $\Mult(S)$, and $\Z(J)=\prod_{i=1}^k\Z(L_i)$, so
        $$
            c_{p'}^k\mid m\mid|J\cap\Z(\olG)|\mid|\Z(J)|\mid|\Mult(S)|^k.
        $$
        Therefore $c_{p'}\mid|\Mult(S)|$, which contradicts Lemma~\ref{simpleinput}.
        This contradiction shows that every $p$-element of class size $a$ lies in $\rmO_p(G)$.

        Now let $g\in G$ with $\Ind(G,g)=a$.
        Each primary component of $g$ has index $1$ or $a$, and hence lies in $\Z(G)\leq\F(G)$ or in $\rmO_p(G)\leq\F(G)$ for some prime $p$.
        Thus $g\in\F(G)$, which implies that $\M(G)\leq\F(G)$ and $\M(G)$ is nilpotent.

        \medskip\noindent\emph{Step 5. $\M(G)$ has nilpotency class at most three, and this bound is sharp.}

        Let $M=\M(G)$.
        Write $\xg_i(M)$ for the $i$-th term of the lower central series of $M$,
        defined by $\xg_1(M)=M$ and $\xg_{i+1}(M)=[\xg_i(M),M]$ for $i\geq 1$.
        Since $M$ is nilpotent, $M=\F(M)$.
        By \cite[Theorem~D]{Isaacs2008}, $\xg_5(M)=1$.
        Let $D=M'$.
        Define $\varphi\colon D\to \xg_3(M)$ by $d\mapsto [d,x]$,
        where $x$ is an element of index $a$ in $G$.
        Since $[D,\xg_3(M)]\leq\xg_5(M)=1$,
        $$\varphi(d_1 d_2)
          =[d_1 d_2,x]
          =[d_1,x]^{d_2}[d_2,x]
          =[d_1,x][d_2,x]
          =\varphi(d_1)\varphi(d_2)
        $$
        for $d_1, d_2\in D$.
        Hence $\varphi$ is a homomorphism.
        Its kernel is $\C_D(x)$, and its image $K$ is centralized by $D$ and
        normalized by $\C_G(x)$ since $[d,x]^c=[d^c,x]$ for $d\in D$ and $c\in\C_G(x)$.
        Thus $K$ is normal in $U=D\C_G(x)$, and $|K|=|D:\C_D(x)|=|x^U|$.
        For $1\ne t\in K$ we have
        $$
            |t^G|\leq |G:U|\,|t^U| < |G:U|\,|K|=|x^G|=a,
        $$
        since $t^U\subseteq K\setminus\{1\}$.
        The minimality of $a$ gives $K\leq\Z(G)$.
        Since $\Z(G)$ and the elements of index $a$ generate $M$,
        we have $\xg_3(M)=[D,M]\leq\Z(G)$, which implies that $\xg_4(M)=1$.

        For sharpness, take $P=\mathrm{SmallGroup}(243,3)$ in GAP \cite{GAP}.
        It is easy to check that $\N(P)=\{1,9\}$ and
        $P$ has nilpotency class $3$.\qed

    \section*{AI Declaration}

    We used ChatGPT (OpenAI) to help develop the arguments leading to Lemma~\ref{simpleinput} and the \hyperref[main]{Main Theorem}.
    We checked every proof ourselves and rewrote the proofs in our own words.
    We take full responsibility for the results and their presentation.

\end{document}